\documentclass[11pt]{article}

\usepackage[T1]{fontenc}
\usepackage{amsmath,amssymb,amsthm}
\usepackage[margin=1in]{geometry}
\usepackage{mathtools}
\usepackage{xcolor}
\usepackage{url}
\usepackage{stmaryrd}
\usepackage{hyperref}
\hypersetup{hidelinks}

\newtheorem{theorem}{Theorem}

\newtheorem{lemma}[theorem]{Lemma}
\newtheorem{proposition}[theorem]{Proposition}
\newtheorem{remark}[theorem]{Remark}

\newtheorem{definition}[theorem]{Definition}
\newtheorem{exercise}[theorem]{Exercise}

\newcommand{\kk}{k}
\newcommand{\F}{\mathbb{F}}

\newcommand{\Z}{\mathbb{Z}}
\newcommand{\coeff}[2]{\bigl[#1\bigr]#2}
\DeclareMathOperator{\Vol}{Vol}
\newcommand{\Th}{\Theta}
\newcommand{\uu}{u_1^{p-1}\cdots u_m^{p-1}}

\title{Four ways of looking at Glynn's determinant formula}
\author{Eric Katz}
\date{}

\begin{document}
\maketitle
\begin{abstract}
We give four proofs of a determinantal identity in positive characteristic discovered by David Glynn. These proofs make use of the combinatorial and arithmetic nature of the identity and give us the opportunity to discuss the invariance properties of polynomials, formal power series, point-counting over finite fields, and the Cartier operator on differential forms. This manuscript is a collaboration with ChatGPT and an experiment in turning AI-assisted mathematics into an expository article. 
\end{abstract}

While studying hyperdeterminants in characteristic $p$, David Glynn \cite[Theorem~4.1]{Glynn} discovered the following
beautiful determinantal identity for the case $q=p$: 

\begin{theorem}\label{thm:identity}
Let \(\kk\) be a field of characteristic $p$. Let $q=p^e$ for some positive integer $e$, and let
\(X=(x_{ij})\in\operatorname{Mat}_{m\times m}(\kk)\) be an $(m\times m)$-matrix with entries in $\kk$.
For indeterminates \(u_1,\ldots,u_m\), write
\[
  \ell_j=\sum_{i=1}^m x_{ij}u_i
  \qquad (1\le j\le m).
\]
In the polynomial ring \(\kk[u_1,\ldots,u_m]\), one has
\[
  \prod_{j=1}^m \ell_j^{\,q-1}
  \equiv (\det X)^{q-1}\prod_{i=1}^m u_i^{\,q-1}
  \pmod{(u_1^q,\ldots,u_m^q)}.
\]
\end{theorem}

This identity is an example of a class of identities arising from the action of Frobenius on a characteristic $p$ algebra \cite{AKOPP} and called Parseval--Rayleigh identities in the literature. Indeed, it is a special case of the Parseval--Rayleigh identity for homogeneous complete intersections \cite{AOPP:Completeintersection}. Here Frobenius is the self-map of a characteristic $p$ algebra given by $x\mapsto x^p$. Because, in characteristic $p$, $(x+y)^p=x^p+y^p$, 
this map is a ring homomorphism.

Frobenius identities (in the form of volume identities) were instrumental in the Papadakis--Petrotou proof of the $g$-theorem for simplicial spheres \cite{PP}, a result constraining the face numbers of simplicial complexes homeomorphic to spheres. The explicit connection to Frobenius identities did not emerge until the  later work of Adiprasito--Papadakis--Petrotou \cite{APP:lattice} and Karu--Larson--Stapledon \cite{KLS}. See \cite{KX} for another proof of the $g$-theorem and \cite{K:g} for an expository account.

Because of the arithmetic and combinatorial nature of the identity, we thought that there might be a number of interesting proofs, illuminating its different aspects. After an hour and a half of prompting ChatGPT, we had at least four (although it took many more prompts to help edit the draft of this article). While this identity can be proved fairly easily, it provides motivation for introducing formal power series, point counts over finite fields, and the action of Frobenius on differential forms. 
We provide this manuscript as an experiment in collaborating with an LLM to create an enjoyable and, we hope, beautiful expository article.

\section{Plausibility: the identity in characteristic $2$}

When faced with an identity, one first should ask, {\em is it plausible?} In that direction, let's consider the identity in characteristic $2$ for $q=2$:
\[
  \prod_{j=1}^m \ell_j
  \equiv (\det X)\prod_{i=1}^m u_i
  \pmod{(u_1^2,\ldots,u_m^2)}.
\]

Here, the proof is very simple. Write $[m]=\{1,\dots,m\}$. In characteristic $2$, $-1=1$, and so the usual formula for the determinant of a matrix becomes the following sum over permutations of $[m]$
\[\det X=\sum_{\sigma\colon [m]\overset{\sim}\rightarrow [m]} \prod_{j=1}^m\left(x_{\sigma(j)j}\right).
\]
On the other hand,
\[\prod_{j=1}^m \ell_j=\sum_{f\colon [m]\rightarrow [m]} \prod_{j=1}^m\left(x_{f(j)j}u_{f(j)}\right)\]
Only the terms corresponding to bijective $f$ survive reduction modulo $u_1^2,\dots,u_m^2$. These each contribute the monomial  $u_1\cdots u_m$. This gives 
\[\sum_{f\colon [m]\overset{\sim}\rightarrow [m]} \prod_{j=1}^m\left(x_{f(j)j}u_1\cdots u_m\right)=(\det X)u_1\cdots u_m.\]

\section{Observations about finite characteristic and Glynn's identity}

Let $K$ be a field of characteristic $p$, and let $R=K[x_1,\dots,x_m]$ be a polynomial ring over $K$. The function $R\to R$ given by $x\mapsto x^p$ is called the {\em $p$-power Frobenius}. It is a ring homomorphism: for $a,b\in R$: $(ab)^p=a^pb^p$ and
\[(a+b)^p=\sum_{i=0}^p\binom{p}{i}a^ib^{p-i}=a^p+b^p\]
where the final equality is a consequence of $\binom{p}{i}$ being divisible by $p$ for $1\leq i\leq p-1$.
Observe that 
\[\frac{\partial x_i^p}{\partial x_i}=px_i^{p-1}=0\]
giving a nonconstant function with vanishing derivative.

We record here the following observation about polynomials in indeterminates $t_1,\dots,t_m$ over a field $K$ of characteristic $p$. For $\alpha=(\alpha_1,\dots,\alpha_m)\in \Z_{\geq 0}^m$, we write
\[\mathbf{t}^\alpha=t_1^{\alpha_1}\cdots t_m^{\alpha_m}.\]
We say the total degree of the monomial is $|\alpha|=\alpha_1+\ldots+\alpha_m$.
\begin{lemma}\label{lem:frobenius}
For any polynomial $P(\mathbf{t})=\sum_\alpha c_\alpha {\mathbf t}^\alpha$ over $K$,
\[
 P(\mathbf t)^q=\sum_\alpha c_\alpha^q {\mathbf t}^{q\alpha}.
\]
\end{lemma}

We can deduce Glynn's identity for $q=p^e$ from $q=p$.

\begin{proposition}
Suppose
\[
  \prod_{j=1}^m \ell_j^{\,p-1}
  \equiv (\det X)^{p-1}\prod_{i=1}^m u_i^{\,p-1}
  \pmod{(u_1^p,\ldots,u_m^p)}.
\]
Then the same identity holds with $p$ replaced by $q=p^e$ for $e\in \Z_{\geq 1}$.
\end{proposition}

\begin{proof}
  We induct on $e$. We rewrite Glynn's identity as
  \begin{equation} \label{eq:glynnerror}
  \prod_{j=1}^m \ell_j^{\,p-1}
  = (\det X)^{p-1}\prod_{i=1}^m u_i^{\,p-1} + \sum_i u_i^{p}M_i      
  \end{equation}
  for some polynomials $M_i$.
  For the inductive step, suppose the identity is true for $q/p$:
  \[
  \prod_{j=1}^m \ell_j^{\,q/p-1}
  = (\det X)^{q/p-1}\prod_{i=1}^m u_i^{\,q/p-1} + \sum_i u_i^{q/p}J_i
  \]
  for some polynomials $J_i$.
  Raise both sides of the identity to the $p$th power and multiply by $\prod_{j=1}^m \ell_j^{\,p-1}$ to obtain
  \begin{align*}
  \prod_{j=1}^m \ell_j^{\,q-1}
  &= (\det X)^{q-p}\prod_{i=1}^m u_i^{\,q-p}\prod_{j=1}^m \ell_j^{\,p-1} + \sum_i u_i^{q}J'_i\\
  &= (\det X)^{q-1}\prod_{i=1}^m u_i^{\,q-1} + \sum_i u_i^{q}J''_i
  \end{align*}
  where  we used \eqref{eq:glynnerror} in the last step and $J'_i$ and $J''_i$ are some  polynomials.
  \end{proof}

  Henceforth, we will concentrate on the case where $q=p$.
  
  We can reformulate Glynn's identity as a universal polynomial identity in characteristic $p$. We observe that the left side of Glynn's identity, $\ell_1^{p-1}\dots \ell_m^{p-1}$ is a polynomial in the variables $x_{ij}$ and $u_j$. Since each $\ell_j$ is linear in $u_1,\dots,u_m$, the total degree of the left side in the variables $u_1,\dots,u_m$ is $m(p-1)$. Hence, the only monomials in it that are not divisible by some $u_j^p$ are multiples of $u_1^{p-1}\dots u_m^{p-1}$. Therefore, we may rewrite the identity as 
\begin{equation} \label{eq:glynnindegree}
  [u_1^{p-1}\dots u_m^{p-1}] \prod_{j=1}^m \ell_j^{\,p-1}
  = (\det X)^{p-1} 
\end{equation}
where $[u_1^{p-1}\dots u_m^{p-1}]$ means extracting the coefficient of $u_1^{p-1}\cdots u_m^{p-1}$. 
We can therefore treat the left and right sides of \eqref{eq:glynnindegree} as polynomials $L(x_{ij})$ and $R(x_{ij})$ in $\{x_{ij}\}$.

\section{Proof by invariance properties}

Our first proof observes that the left and right sides of Glynn's formula have the same transformation behavior under elementary column operations and are equal for the identity matrix and for matrices with a zero column. Because any $(m\times m)$-matrix can be reduced to one of these cases, they must be equal. To prove the universal formula, we will work over the field
\[K\coloneqq k(x_{ij})\]
obtained by adjoining indeterminates corresponding to the entries of the matrix. We rephrase Glynn's determinantal identity as follows:

\begin{theorem}
Let \(X=(x_{ij})\in\operatorname{Mat}_{m\times m}(K)\).
For indeterminates \(u_1,\ldots,u_m\), let
\[
  \ell_j=\sum_{i=1}^m x_{ij}u_i
  \qquad (1\le j\le m).
\]
In the truncated polynomial ring $A=K[u_1,\ldots,u_m]/(u_1^p,\ldots,u_m^p),$
\[
  \prod_{j=1}^m \ell_j^{\,p-1}
  \equiv (\det X)^{p-1}\prod_{i=1}^m u_i^{\,p-1}.
\]
\end{theorem}

\begin{proof}
We will study how the two sides of the identity behave under elementary column operations on $X$.

Applying the $p$-power Frobenius to any linear form \(\ell=\sum_i a_i u_i\) gives
\[
  \ell^p=\sum_i a_i^p u_i^p=0\qquad\text{in }A.
\]
For the first column operation, replace column \(j\) of $X$ by column \(j\) plus \(c\) times
column \(j'\), where \(j\ne j'\) and $c\in K$. The corresponding linear form
\(\ell_j\) is replaced by \(\ell_j+c\ell_{j'}\). In \(A\),
\begin{align*}
  (\ell_j+c\ell_{j'})^{p-1}\ell_{j'}^{p-1}
  &=\sum_{r=0}^{p-1}\binom{p-1}{r}
       c^r\ell_j^{p-1-r}\ell_{j'}^{p-1+r}\\
  &=\ell_j^{p-1}\ell_{j'}^{p-1},
\end{align*}
since every term with \(r\ge1\) contains \(\ell_{j'}^p=0\).
Thus, the left side is unchanged, just as \(\det X\) is unchanged.

Scaling a column by \(c\in K^*\) multiplies the left side by
\(c^{p-1}\), the same factor by which \((\det X)^{p-1}\) changes.
Interchanging two columns leaves the left side unchanged; this also agrees
with the determinant, because \((-1)^{p-1}=1\) in characteristic \(p\).

If \(X\) is nonsingular, Gaussian elimination reduces it to the
identity matrix. Since the two expressions transform in the same way
under each elementary column operation, it suffices to check the case
\(X=I_m\), where it is immediate:
\[
  \prod_{i=1}^m u_i^{p-1}
        =(\det I_m)^{p-1}\prod_{i=1}^m u_i^{p-1}.
\]
If \(X\) is singular, elementary column operations produce a zero
column. Hence, both left and right sides are $0$.
\end{proof}

\begin{remark}
  An equivalent proof, phrased in more group-theoretic terms, was given by Lenstra \cite{Lenstra}.
  The proofs of the volume identities in \cite{KX} and \cite{KLS} are analogous to this proof.
\end{remark}
\section{Proof by formal power series}

We can prove Glynn's identity by extracting the coefficient of a formal power series using MacMahon's Master Theorem following Gjergji Zaimi's answer on MathOverflow \cite{Zaimi}. Here a formal power series  \cite{Stanley:EC1} will be an expression in indeterminates $t_1,\dots,t_m$ of the form
\[G(\mathbf t)=\sum_{\alpha} c_{\alpha} \mathbf t^\alpha\]
where the sum is over $\alpha=(\alpha_1,\dots,\alpha_m)\in \Z_{\geq 0}^m$ and $c_\alpha\in K$. We can add and multiply such expressions using the usual rules for power series. Because we do not worry about convergence, the formal power series cannot in general be evaluated at points, but one can speak of the coefficient $c_\alpha$ of any monomial ${\mathbf t}^{\alpha}$. We denote the ring of formal power series by $K\llbracket t_1,\dots,t_m\rrbracket$.

For a power series $G(\mathbf t)$ with constant term equal to $1$, one can write 
\[G(\mathbf{t})=1+H(\mathbf{t})\] 
where the total degree of any monomial in $H(\mathbf{t})$ is at least $1$. 
We can expand
\[G(\mathbf{t})^{-1}=(1+H(\mathbf{t}))^{-1}=1-H(\mathbf{t})+H(\mathbf{t})^2-H(\mathbf{t})^3+\dots.\]
If one wishes to extract the coefficient of $t_1^{r_1}\ldots t_m^{r_m}$, one only needs to look at 
\[1-H(\mathbf{t})+H(\mathbf{t})^2+\dots+(-1)^r H(\mathbf{t})^r\]
where $r=r_1+\dots+r_m$. Therefore, any fixed coefficient is determined by finitely many terms in the above power series and is well-defined.

We will employ MacMahon's Master Theorem, a powerful tool for generating combinatorial identities \cite{BR:CMT}. 

\begin{theorem}[MacMahon's Master Theorem]
Let $K$ be a field, and let $u_1,\dots,u_m$ and $t_1,\dots,t_m$ be indeterminates.
Let $X=(x_{ij})$ be an
$m\times m$ matrix over $K$, and write
\[
\ell_j=\sum_{i=1}^m x_{ij}u_i
\qquad (1\leq j\leq m).
\]
Let $T=\operatorname{diag}(t_1,\ldots,t_m)$.
For any nonnegative integers $r_1,\ldots,r_m$, we have the following identity
\[
[u_1^{r_1}\cdots u_m^{r_m}]
\prod_{j=1}^m \ell_j^{r_j}
=
[t_1^{r_1}\cdots t_m^{r_m}]
\frac{1}{\det(I-XT).
}
\]
Here the reciprocal is interpreted as a formal power
series in $K\llbracket t_1,\ldots,t_m\rrbracket$.
\end{theorem}

\begin{proof}
For an $m\times m$ matrix $B=(b_{ij})$ over $K$, consider the substitution
\[
u_j\longmapsto \sum_{i=1}^m b_{ij}u_i,
\]
considered as a homomorphism $K[u_1,\dots,u_m]\to K[u_1,\dots,u_m]$.
This induces a linear transformation $\Phi_B|_{V_d}$ on the
vector space $V_d$ of homogeneous polynomials of
degree $d$ in $u_1,\ldots,u_m$. This vector space has {\em the monomial basis} given by monomials of the form $u_1^{d_1}\ldots u_m^{d_m}$ with $d_1,\dots,d_m\geq 0$ and $d_1+d_2+\cdots+d_m=d$.

We first show the following identity of formal power series in $K\llbracket z\rrbracket$,
\begin{equation}\label{eq:trace-identity}
\sum_{d\geq 0}\operatorname{tr}(\Phi_B|_{V_d})z^d
=\frac{1}{\det(I-zB)}.
\end{equation}
We claim that both sides of the equation are invariant under conjugation of $B$. Indeed, for any invertible matrix $S$
\[\Phi_{S^{-1}BS}=\Phi_{S^{-1}}\circ \Phi_B\circ \Phi_S=\Phi_{S}^{-1}\circ \Phi_B \circ\Phi_S\]
Since trace and determinant are unchanged by conjugation, we may
extend the field and replace $B$ by an upper triangular conjugate matrix. 
Let $\lambda_1,\ldots,\lambda_m$ be its
diagonal entries. Then $\Phi_B|_{V_d}$ is triangular in the monomial basis, with
diagonal entries
\[
\lambda_1^{d_1}\cdots\lambda_m^{d_m},
\qquad d_1+\cdots+d_m=d.
\]
Consequently,
\[\sum_{d\geq 0}\operatorname{tr}(\Phi_B|_{V_d})z^d
=\sum_{d_1,\ldots,d_m\geq 0}
  \lambda_1^{d_1}\cdots\lambda_m^{d_m}
  z^{d_1+\cdots+d_m}\\
=\prod_{i=1}^m\frac{1}{1-\lambda_i z}\\
=\frac{1}{\det(I-zB)}.
\]

We now apply \eqref{eq:trace-identity} over the field $K(t_1,\dots,t_m)$, taking $B=XT$, where
$T=\operatorname{diag}(t_1,\ldots,t_m)$.
The corresponding substitution is
\[
u_j\longmapsto t_j\ell_j.
\]
In particular, it sends a monomial
$u_1^{d_1}\cdots u_m^{d_m}$ to
\[
t_1^{d_1}\cdots t_m^{d_m}
\ell_1^{d_1}\cdots\ell_m^{d_m}.
\]
Its diagonal entry in the monomial basis is
therefore
\[
t_1^{d_1}\cdots t_m^{d_m}
[u_1^{d_1}\cdots u_m^{d_m}]
\prod_{j=1}^m\ell_j^{d_j}.
\]
Summing over all monomials of degree $d$ gives
\[
\operatorname{tr}(\Phi_{XT}|_{V_d})
=
\sum_{\substack{d_1,\ldots,d_m\geq 0\\
d_1+\cdots+d_m=d}}
t_1^{d_1}\cdots t_m^{d_m}
[u_1^{d_1}\cdots u_m^{d_m}]
\prod_{j=1}^m\ell_j^{d_j}.
\]

Since every entry of $XT$ has positive degree in
the variables $t_1,\ldots,t_m$, we may set $z=1$
in \eqref{eq:trace-identity} and sum over $d$.
This gives the formal power series identity
\[
\frac{1}{\det(I-XT)}
=
\sum_{d_1,\ldots,d_m\geq 0}
t_1^{d_1}\cdots t_m^{d_m}
[u_1^{d_1}\cdots u_m^{d_m}]
\prod_{j=1}^m\ell_j^{d_j}.
\]
Comparing coefficients of
$t_1^{r_1}\cdots t_m^{r_m}$ proves MacMahon's
Master Theorem.
\end{proof}

\begin{lemma}\label{lem:replace}
Let $A(\mathbf t)$ be a polynomial with constant term equal to $1$. Then over a field of characteristic $p$
\[[t_1^{p-1}\dots t_m^{p-1}]\frac{1}{A}=[t_1^{p-1}\dots t_m^{p-1}]A^{p-1}.\]
\end{lemma}
\begin{proof}
Since $A$ has constant term $1$, we may write the following formal power series identity
\[
 \frac{1}{A}=A^{p-1}\frac1{A^p}.
\]
Now, the constant term of $A^p$ is $1$ and by Lemma~\ref{lem:frobenius}, every exponent in every monomial of $A^p$ is divisible by $p$. 
By the expression for the inverse in formal power series rings, the same is true for $1/A^p$. Therefore, the only terms that can contribute to the coefficient of $t_1^{p-1}\ldots t_m^{p-1}$ in $A^{p-1}(1/A^p)$ come from $A^{p-1}\cdot 1$. Hence,
\[[t_1^{p-1}\dots t_m^{p-1}]A^{p-1}\frac1{A^p}=[t_1^{p-1}\dots t_m^{p-1}]A^{p-1}. \qedhere\]
\end{proof}

\begin{proof}[Proof of Glynn's formula]
Set $D(\mathbf{t})=\det(I-XT)$. By MacMahon's Master Theorem and Lemma~\ref{lem:replace},
\[
[u_1^{p-1}\cdots u_m^{p-1}]
\prod_{j=1}^m \ell_j^{p-1}
=
[t_1^{p-1}\cdots t_m^{p-1}]
\frac{1}{D(\mathbf t)}=[t_1^{p-1}\cdots t_m^{p-1}]D(\mathbf t)^{p-1}.
\]
Now, 
\[
D(\mathbf{t})=\det(I-XT)=
\begin{vmatrix}
1-x_{11}t_1 & -x_{12}t_2 & \cdots & -x_{1m}t_m\\
-x_{21}t_1 & 1-x_{22}t_2 & \cdots & -x_{2m}t_m\\
\vdots & \vdots & \ddots & \vdots\\
-x_{m1}t_1 & -x_{m2}t_2 & \cdots & 1-x_{mm}t_m
\end{vmatrix}.
\]
As a polynomial, $D(\mathbf t)$ has total degree at most $m$ with degree-$m$ homogeneous component equal to $\det(-XT)=(-1)^m\det(XT)$. Since 
\[
XT=
\begin{pmatrix}
x_{11}t_1 & x_{12}t_2 & \cdots & x_{1m}t_m\\
x_{21}t_1 & x_{22}t_2 & \cdots & x_{2m}t_m\\
\vdots & \vdots & \ddots & \vdots\\
x_{m1}t_1 & x_{m2}t_2 & \cdots & x_{mm}t_m
\end{pmatrix}.
\]
is obtained from $X$ by multiplying the $i$th column by $t_i$, $\det(XT)=(t_1\dots t_m)\det(X)$.
Therefore, 
\[[t_1^{p-1}\cdots t_m^{p-1}]D(\mathbf t)^{p-1}=[t_1^{p-1}\cdots t_m^{p-1}](-1)^{m(p-1)}(\det XT)^{p-1}=(\det X)^{p-1}.\qedhere\]
\end{proof}

\section{Proof by point-counting}

  We will give a proof using point-counting over finite fields.  Recall that
   $L(x_{ij})$ and $R(x_{ij})$ denote the left and right sides of \eqref{eq:glynnindegree}. As can easily be verified, each has degree at most $p-1$ in each individual variable $x_{ij}$. Consequently, to establish their  equality, it suffices to check that they agree for each matrix over $\F_p$, as the following lemma shows.  This proof is reminiscent of Glynn's original argument.

\begin{lemma}\label{lem:interpolation}
Suppose $H\in\F_p[t_1,\ldots,t_m]$ has degree at most $p-1$ in each
individual variable $t_i$. If
\[
 H(a_1,\ldots,a_m)=0
 \qquad\text{for every }(a_1,\ldots,a_m)\in\F_p^m,
\]
then $H$ is the zero polynomial.
\end{lemma}

\begin{proof}
We use induction on $m$. For $m=1$, a nonzero polynomial of degree
at most $p-1$ cannot have $p$ distinct roots.
For larger $m$, write
\[
  H=\sum_{r=0}^{p-1}h_r(t_1,\ldots,t_{m-1})t_m^r.
\]
Fix any $(a_1,\ldots,a_{m-1})\in\F_p^{m-1}$. As a polynomial in $t_m$,
$H(a_1,\ldots,a_{m-1},t_m)$ has degree at most $p-1$ and vanishes at
all $p$ elements of $\F_p$. Hence all its coefficients vanish:
$h_r(a_1,\ldots,a_{m-1})=0$ for every $r$. Applying the induction
hypothesis to each $h_r$ gives $h_r=0$ for all $r$.
\end{proof}

\begin{remark}
  The degree condition is necessary. The polynomial $x^p-x$ vanishes on all of $\F_p$ but is nonzero.
\end{remark}

We can extract coefficients of polynomials by summing over powers.

\begin{lemma} \label{lem:powers}
For every integer $d\ge0$,
\[
  \sum_{t\in\F_p}t^d
  =\begin{cases}
      -1,& d>0\text{ and }p-1\mid d,\\
       0,& \text{otherwise}.
    \end{cases}
\]
In particular, the sum is $0$ when $d=0$.
\end{lemma}

\begin{proof}
If $d=0$, the sum is $p=0$ in $\F_p$. If $d>0$ is divisible by
$p-1$, every nonzero $t$ satisfies $t^d=1$, so the sum is
$p-1=-1$.

In the remaining case, write $d\equiv r\pmod{p-1}$ with
$1\le r\le p-2$. The polynomial $T^r-1$ has at most $r$ roots, and so there exists a non-root $c\in \F_p^*$. Since $c\ne 0$, multiplication by $c$ is a bijection on the set $\F_p$.
Hence, the sum $s=\sum_{t\in\F_p}t^d$ satisfies
\[
  s=\sum_{t\in\F_p}(ct)^d=c^d s=c^r s.
\]
Since $c^r\ne1$, $s=0$.
\end{proof}

\begin{lemma}\label{lem:coefficient}
Suppose $P\in\F_p[u_1,\ldots,u_m]$ is homogeneous of total degree
$m(p-1)$. Then
\begin{equation}\label{eq:extraction}
  \coeff{u_1^{p-1}\cdots u_m^{p-1}}{P}
  =(-1)^m\sum_{u\in\F_p^m}P(u).
\end{equation}
\end{lemma}

\begin{proof}
Because the left and right sides of the desired identity are linear in $P$, it suffices to verify their equality for a monomial
$P=u_1^{d_1}\cdots u_m^{d_m}$, with $\sum_i d_i=m(p-1)$.
The  sum over $\F_p^m$ factors as
\[
  \sum_{u\in\F_p^m} u_1^{d_1}\cdots u_m^{d_m}
  =\prod_{i=1}^m\left(\sum_{t\in\F_p}t^{d_i}\right).
\]
By Lemma~\ref{lem:powers}, this product can be nonzero only if each
$d_i$ is a positive multiple of $p-1$. Since the degrees sum to
$m(p-1)$, this happens only for $d_1=\cdots=d_m=p-1$.
In this case the product is $(-1)^m$.  Thus,
\[  \sum_{u\in\F_p^m} u_1^{d_1}\cdots u_m^{d_m}
  = \begin{cases}
      (-1)^m &\text{if }d_1=\dots=d_m=p-1\\
      0 &\text{otherwise,}
 \end{cases}
\]
which equals $(-1)^m[u_1^{p-1}\dots u_m^{p-1}]u_1^{d_1}\cdots u_m^{d_m}$.
\end{proof}

Now, we prove Glynn's identity for a matrix with entries in $\F_p$.

\begin{proposition} \label{p:glynnexplicit}

Let $A=[a_{ij}]$ be an $(m\times m)$-matrix over $\F_p$. Write 
\[
  f_A(u)=\prod_{j=1}^m\left(\sum_{i=1}^m a_{ij}u_i\right).
\]
We have the equality
\[[u_1^{p-1}\dots u_m^{p-1}]f_A(u)^{p-1}=\det(A)^{p-1}.\]
\end{proposition}

\begin{proof}
Observe that 
\[\det(A)^{p-1}=\begin{cases}
    1&\text{if $A$ is nonsingular}\\
    0&\text{otherwise.}
\end{cases}\]
and for $u\in \F_p^m$,
\[
f_A(u)^{p-1}=\begin{cases}
    1 &\text{if }f_A(u)\ne0\\
    0 &\text{otherwise}.
\end{cases}
\]
Hence $f_A$ is nonvanishing exactly on the set 
\[
  N(A)=\{u\in\F_p^m : A^Tu\in(\F_p^*)^m\}.
\]
Therefore, by Lemma~\ref{lem:coefficient},
\[[u_1^{p-1}\dots u_m^{p-1}]f_A(u)^{p-1}=(-1)^m\sum_{u\in \F_p^m} f_A(u)^{p-1}=(-1)^m|N(A)|.\]
It suffices to show that in $\F_p$,
\[
  |N(A)|=\begin{cases}
         (-1)^m& \text{if }A\text{ is nonsingular},\\
         0& \text{if }A\text{ is singular}.
       \end{cases}
\]
Consider the linear map given by multiplication by the transpose of $A$, $A^T\colon\F_p^m\to\F_p^m$.
If $A$ is invertible, $A^T$ is a bijection on $\F_p^m$.
Therefore $|N(A)|=(p-1)^m$, which equals $(-1)^m$ in $\F_p$.

If $A$ is singular of rank $r<m$, for each $v\in \F_p^m$, the preimage $(A^T)^{-1}(v)$ is either empty or contains exactly $p^{m-r}$ points by the rank--nullity theorem. Hence,
\[|N(A)|=\sum_{v\in (\F_p^*)^m} |(A^T)^{-1}(v)|\]
is divisible by $p^{m-r}$, and thus equal to $0$ in $\F_p$.
\end{proof}

\begin{proof}[Proof of Glynn's formula]
By Proposition~\ref{p:glynnexplicit}, $L(a_{ij})-R(a_{ij})=0$ for any $(a_{ij})\in \F_p^{m\times m}$. 
Therefore, $L(x_{ij})=R(x_{ij})$ as polynomials by Lemma~\ref{lem:interpolation}.  
\end{proof}

\begin{remark}
    For more on point-counting over finite fields, we enthusiastically recommend \cite{IrelandRosen}. 
\end{remark}
\section{Proof by Cartier operators}

Our last proof is a little less elementary and makes use of the Cartier operator on differential forms over a field of characteristic $p$.    In spirit, this proof is closest to the approach of \cite{AKOPP}. Let  $R\coloneqq K[u_1,\ldots,u_m]$ be the polynomial ring over $K\coloneqq \F_p(x_{ij})$. We define the $R$-module of K\"{a}hler differentials $\Omega^1_R$ of $R$ (over $K$) to be the free $R$-module with basis $du_1,\dots,du_m$. For details on this construction in greater generality, we recommend \cite{Eisenbud}.
An expression $\alpha=\sum_i P_i\,du_i$ for $P_i\in R$ is called a \emph{polynomial $1$-form}. 
For $P\in R$, we define $dP\in \Omega^1_R$ to be
\[
dP=\sum_i\frac{\partial P}{\partial u_i}\,du_i.
\]
This definition gives additivity and the Leibniz rule:
\[d(P+Q)=dP+dQ,\quad d(PQ)=PdQ+QdP.\]
Now, we take $\Omega_R^{\bullet}$ to be the exterior algebra on $\Omega_R^1$, which is a graded-commutative algebra whose underlying free $R$-module has basis elements of the form
\[du_{i_1}\wedge\dots \wedge du_{i_r}\]
for $1\leq i_1<\dots<i_r\leq m$. An element of the form
\[P du_{i_1}\wedge\dots \wedge du_{i_r}\]
is said to be {\em basic} of degree $r$. We can decompose $\Omega_R^\bullet$ as
\[\Omega_R^\bullet\cong \bigoplus_{r=0}^m \Omega^r_R\]
where $\Omega^r_R$ is the free $R$-module generated by elements of degree $r$. We follow the convention that $\Omega^0_R\cong R$, generated by the empty tensor. 
Multiplication in $\Omega_R^\bullet$ is given by the wedge product
\[\left(du_{i_1}\wedge\dots \wedge du_{i_r}\right)\wedge \left(du_{j_1}\wedge\dots \wedge du_{j_s}\right)\coloneqq
du_{i_1}\wedge\dots \wedge du_{i_r}\wedge du_{j_1}\wedge\dots \wedge du_{j_s}
\]
where the expression on the right is simplified by the relations
\[du_i\wedge du_j=-du_j\wedge du_i,\quad du_i\wedge du_i=0.\]
It is a consequence of the definitions that $dP\wedge dP=0$. By checking the formula on basic differential forms and using linearity, we can show that for $\omega_1\in \Omega^{r_1}_R$, $\omega_2\in \Omega^{r_2}_R$,
\[\omega_2\wedge\omega_1=(-1)^{r_1 r_2}\omega_1\wedge\omega_2.\]

We define the exterior differential $d\colon \Omega^r_R\to \Omega^{r+1}_R$ by 
\[d\left(P du_{i_1}\wedge\dots \wedge du_{i_r}\right)\coloneqq dP \wedge du_{i_1}\wedge\dots \wedge du_{i_r}\]
and extending $K$-linearly. In particular, for \(\beta\in \Omega^{m-1}_R\) given by
\[
\beta=\sum_{i=1}^m(-1)^{i-1}B_i\
  du_1\wedge\cdots\wedge\widehat{du_i}\wedge\cdots\wedge du_m,
\]
we have
\[d\beta=\sum_{i=1}^m\frac{\partial B_i}{\partial u_i}\,
  du_1\wedge\cdots\wedge du_m\]
For homogeneous $\omega,\nu\in \Omega^\bullet_R$,
\[d\left(\omega\wedge\nu\right) = d\omega\wedge \nu+(-1)^{\deg \omega} \omega\wedge d\nu.\]
This is a straightforward verification: since each side is linear in $\omega$ and $\nu$, it suffices to prove this for basic differential forms which is a straightforward application of the usual Leibniz rule.

A differential form $\omega\in \Omega^r_R$ is {\em exact} if it is equal to $d\nu$ for $\nu\in \Omega^{r-1}_R$. We say $\omega$ is {\em closed} if $d\omega=0$. An exact form is closed by the equality of mixed partial derivatives. Observe that if $\omega$ is closed and $d\nu$ is exact, then $\omega\wedge d\nu$ is exact:
\[\omega\wedge d\nu=d\left((-1)^{\deg \omega}\omega\wedge \nu\right)\]
by the Leibniz rule.

The reader is invited to verify that 
\[d\ell_1\wedge\cdots\wedge d\ell_m=(\det X)du_1\wedge\cdots\wedge du_m\]
by considering the determinant as a signed sum over permutations.

\begin{definition}
The {\em volume map} $\Vol\colon \Omega^m_R\to K$ is given by
\[
\Vol(P\,du_1\wedge\cdots\wedge du_m)\coloneqq [\uu]P.
\]   
\end{definition}

This volume vanishes on exact forms:

\begin{lemma}\label{lem:vol}
For any polynomial $B$ and any index $i$,
\[
[\uu]\frac{\partial B}{\partial u_i}=0.
\]
Consequently, for $\beta\in \Omega^{m-1}_R$, $\Vol(d\beta)=0$.
\end{lemma}

\begin{proof}
To obtain a $u_i^{p-1}$ term after differentiating with respect to $u_i$, we would need to differentiate a $u_i^p$ term. Its derivative has coefficient $p=0$ in characteristic $p$. Thus the indicated coefficient vanishes. To prove $\Vol(d\beta)=0$, expand $\beta$ as a sum of basic $(m-1)$-forms.
\end{proof}
Often in characteristic p, the fact that 
\[du_i^p=p u_i^{p-1} du_i=0\] 
takes away some structure while the existence of Frobenius restores it. To this end, we define a function
\[\Theta\colon R\to \Omega^1_R,\quad Q\mapsto Q^{p-1} dQ.\]
This form is closed: $d(Q^{p-1}dQ)=(p-1)Q^{p-2}dQ\wedge dQ=0$.

\begin{remark}
    This definition is motivated by the {\em inverse Cartier operator} \cite[Section~3]{BlickleSchwede} that takes $dQ\in \Omega^1_R$ to the de Rham class $[Q^{p-1} dQ]$, i.e., its equivalence class modulo exact forms.
\end{remark}

The $\Theta$-operator is semilinear and additive up to exact forms.

\begin{lemma}\label{lem:add}
For any scalar $c\in K$,
\[
\Th(cA)=c^p\Th(A).
\]
For any polynomials $A,B$,
\[
\Th(A+B)-\Th(A)-\Th(B)=dH_p(A,B),
\]
for the polynomial $H_p(x,y)\in \Z[x,y]$:
\[
H_p(x,y)=\frac{(x+y)^p-x^p-y^p}{p}.
\]
\end{lemma}
\begin{proof}
The semilinearity formula is immediate. For the addition formula, first note that over $\Z$, 
\[
\frac{\partial H_p}{\partial x}=(x+y)^{p-1}-x^{p-1},\quad \frac{\partial H_p}{\partial y}=(x+y)^{p-1}-y^{p-1}.
\]
Then,
\begin{align*}
    \Th(A+B)-\Th(A)-\Th(B)&=(A+B)^{p-1}(dA+dB)-A^{p-1}dA-B^{p-1}dB\\
    &=\frac{\partial H_p}{\partial x}(A,B)dA+\frac{\partial H_p}{\partial y}(A,B)dB\\
    &=dH_p(A,B)
\end{align*}
where the last equality follows from the chain rule.
\end{proof}

Now, we need an expression for $\Theta(\ell_j)$.

\begin{lemma}\label{lem:linear}
For $\ell_j=\sum_i x_{ij}u_i$, there is a polynomial $M_j$ such that
\[
\Th(\ell_j)=\sum_{i=1}^m x_{ij}^p u_i^{p-1}du_i+dM_j.
\]
\end{lemma}
\begin{proof}
By semilinearity, $\Th(x_{ij}u_i)=x_{ij}^p\Th(u_i)=x_{ij}^{p} u_i^{p-1} du_i$.
The conclusion follows by applying the addition formula inductively to the sum defining $\ell_j$.
\end{proof}

We need one more elementary observation about the volume function.

\begin{lemma}\label{lem:exact}
Suppose $\alpha_1,\ldots,\alpha_m$ and $\alpha_1',\ldots,\alpha_m'$ are closed polynomial $1$-forms, and for each $j$ the difference $\alpha_j-\alpha_j'$ is an exact form. Then
\[
\Vol(\alpha_1\wedge\cdots\wedge\alpha_m)
=\Vol(\alpha_1'\wedge\cdots\wedge\alpha_m').
\]
\end{lemma}
\begin{proof}
Replace the forms one at a time. When $\alpha_j$ is replaced by $\alpha_j'=\alpha_j+dH$, the change in their alternating product is an exact top-degree expression:
\begin{align*}
\alpha_1\wedge\cdots\wedge \alpha'_j\wedge\cdots\wedge\alpha_m-\alpha_1\wedge\cdots\wedge \alpha_j\wedge\cdots\wedge\alpha_m&=
\alpha_1\wedge\cdots\wedge dH\wedge\cdots\wedge\alpha_m\\
&=\pm d(H\,\alpha_1\wedge\cdots\wedge\widehat{\alpha_j}\wedge\cdots\wedge\alpha_m).
\end{align*}
where the last equality follows from the product rule.
Lemma~\ref{lem:vol} says that the volume of an exact top-degree expression is zero, hence
\[\Vol(\alpha_1\wedge\cdots\wedge \alpha'_j\wedge\cdots\wedge\alpha_m)=\Vol(\alpha_1\wedge\cdots\wedge \alpha_j\wedge\cdots\wedge\alpha_m).\qedhere\]
\end{proof}

\begin{proof}[Proof of Glynn's identity]
Apply Lemmas~\ref{lem:linear} and \ref{lem:exact} to the $m$ closed forms $\Th(\ell_j)$:
\begin{align*}
\Vol\bigl(\Th(\ell_1)\wedge\cdots\wedge\Th(\ell_m)\bigr)
&=\Vol\left(\bigwedge_{j=1}^m\sum_{i=1}^m x_{ij}^p u_i^{p-1}du_i\right)\\
&=\Vol\left(\det(X^{[p]})\,\uu\,du_1\wedge\cdots\wedge du_m\right)\\
&=(\det X)^p.
\end{align*}
Here, $X^{[p]}$ is the Frobenius twist of $X$, the matrix obtained by raising all entries to the $p$th power. Because the Frobenius is a ring homomorphism, $\det(X^{[p]})=(\det X)^p$.

On the other hand, by the definition of $\Th$,
\begin{align*}
\Vol\bigl(\Th(\ell_1)\wedge\cdots\wedge\Th(\ell_m)\bigr)
&=\Vol\left(\prod_j \ell_j^{p-1}\;d\ell_1\wedge\cdots\wedge d\ell_m\right)\\
&=(\det X)\Vol\left(\prod_j \ell_j^{p-1}\;du_1\wedge\cdots\wedge du_m\right)\\
&=(\det X)\,[\uu]\prod_j \ell_j^{p-1}.
\end{align*}
Equating the two calculations yields
\[
(\det X)\,[\uu]\prod_j\ell_j^{p-1}=(\det X)^p.
\]
Since $\F_p[x_{ij}]$ is an integral domain and $\det X$ is not the zero polynomial, we may cancel $\det X$. This gives
\[
[\uu]\prod_j\ell_j^{p-1}=(\det X)^{p-1},
\]
as required.
\end{proof}

\section{Concluding remarks}

An identity that first emerged in the study of hyperdeterminants and which is closely related to recent techniques in combinatorics has at least four proofs, each related to its arithmetic and combinatorial properties. The overarching theme of each proof is a way of extracting the coefficient of $\uu$ in a certain polynomial. There are four approaches here:
\begin{enumerate}
    \item quotienting the polynomial ring $K[u_1,\dots,u_m]$ by the ideal generated by $u_1^p,\ldots,u_m^p$, and investigating the action of the general linear group on the $1$-dimensional vector space spanned by $u_1^{p-1}\cdots u_m^{p-1}$;
    \item finding an expression for an arbitrary coefficient of a formal power series and specializing to characteristic $p$;
    \item summing the values of a polynomial over all $\F_p$-points; and
    \item recognizing the coefficient of $\uu$ as a volume functional on a certain exterior algebra.
\end{enumerate}
Each approach draws on a different area of mathematics and hints at deeper connections, some of which are realized in representation theory, combinatorial commutative algebra, and arithmetic geometry.

\begin{exercise}
Let $P \in \F_p[u_1,\ldots,u_m]$ be a homogeneous
polynomial of degree $m(p-1)$. Show that the following are equivalent:
\begin{itemize}
    \item $P \in (u_1^p,\ldots,u_m^p)$.
    \item $\displaystyle \sum_{u \in \mathbb{F}_p^m} P(u) = 0$.
    \item The differential form
    $P\,du_1 \wedge \cdots \wedge du_m$ is exact.
\end{itemize}
\end{exercise}

\bibliographystyle{alphaurl}
\bibliography{references}

@misc{Lenstra,
      title={The unit theorem for finite-dimensional algebras}, 
      author={Hendrik Lenstra},
      year={2017},
      eprint={1703.07273},
      archivePrefix={arXiv},
      primaryClass={math.RA},
}

@article {Glynn,
    AUTHOR = {Glynn, David G.},
     TITLE = {The modular counterparts of {C}ayley's hyperdeterminants},
   JOURNAL = {Bull. Austral. Math. Soc.},
  FJOURNAL = {Bulletin of the Australian Mathematical Society},
    VOLUME = {57},
      YEAR = {1998},
    NUMBER = {3},
     PAGES = {479--492},
      ISSN = {0004-9727},
   MRCLASS = {15A15 (51E20)},
  MRNUMBER = {1623279},
MRREVIEWER = {Gang\ Song\ Leng},
       DOI = {10.1017/S0004972700031890},
}

@misc{AKOPP,
      title={Parseval--{R}ayleigh theory and {L}efschetz properties of ${F}$-pure rings}, 
      author={Karim Alexander Adiprasito and Eric Katz and Ryoshun Oba and Stavros Argyrios Papadakis and Vasiliki Petrotou},
      year={2026},
      eprint={2612.41352},
      archivePrefix={arXiv},
      primaryClass={math.AC},
}

@misc{PP,
      title={The characteristic 2 anisotropicity of simplicial spheres}, 
      author={Stavros Argyrios Papadakis and Vasiliki Petrotou},
      year={2020},
      eprint={2012.09815},
      archivePrefix={arXiv},
      primaryClass={math.AC},
}

@misc{APP:lattice,
      title={Lattice polytopes and semigroup algebras: Generic {L}efschetz properties and {P}arseval--{R}ayleigh identities}, 
      author={Karim Alexander Adiprasito and Stavros Argyrios Papadakis and Vasiliki Petrotou},
      year={2025},
      eprint={2509.14152},
      archivePrefix={arXiv},
      primaryClass={math.CO},
}

@misc{K:g,
      title={Anisotropy, the {P}arseval--{R}ayleigh identity, and the $g$-theorem for simplicial spheres}, 
      author={Eric Katz},
      year={2026},
      eprint={2508.15041},
      archivePrefix={arXiv},
      primaryClass={math.CO},
}

@article {KX,
    AUTHOR = {Karu, Kalle and Xiao, Elizabeth},
     TITLE = {On the anisotropy theorem of {P}apadakis and {P}etrotou},
   JOURNAL = {Algebr. Comb.},
  FJOURNAL = {Algebraic Combinatorics},
    VOLUME = {6},
      YEAR = {2023},
    NUMBER = {5},
     PAGES = {1313--1330},
      ISSN = {2589-5486},
   MRCLASS = {13F55},
  MRNUMBER = {4668930},
MRREVIEWER = {Thanh\ Vu},
       DOI = {10.5802/alco.298},
}

@book {IrelandRosen,
    AUTHOR = {Ireland, Kenneth and Rosen, Michael},
     TITLE = {A classical introduction to modern number theory},
    SERIES = {Graduate Texts in Mathematics},
    VOLUME = {84},
   EDITION = {Second},
 PUBLISHER = {Springer-Verlag, New York},
      YEAR = {1990},
     PAGES = {xiv+389},
      ISBN = {0-387-97329-X},
   MRCLASS = {11-01 (11-02)},
  MRNUMBER = {1070716},
MRREVIEWER = {Glenn\ Stevens},
       DOI = {10.1007/978-1-4757-2103-4},
}

@book {Eisenbud,
    AUTHOR = {Eisenbud, David},
     TITLE = {Commutative algebra},
    SERIES = {Graduate Texts in Mathematics},
    VOLUME = {150},
      NOTE = {With a view toward algebraic geometry},
 PUBLISHER = {Springer-Verlag, New York},
      YEAR = {1995},
     PAGES = {xvi+785},
      ISBN = {0-387-94268-8; 0-387-94269-6},
   MRCLASS = {13-01 (14A05)},
  MRNUMBER = {1322960},
MRREVIEWER = {Matthew\ Miller},
       DOI = {10.1007/978-1-4612-5350-1},
}

@incollection {BlickleSchwede,
    AUTHOR = {Blickle, Manuel and Schwede, Karl},
     TITLE = {{$p^{-1}$}-linear maps in algebra and geometry},
 BOOKTITLE = {Commutative algebra},
     PAGES = {123--205},
 PUBLISHER = {Springer, New York},
      YEAR = {2013},
      ISBN = {978-1-4614-5291-1; 978-1-4614-5292-8},
   MRCLASS = {14F05},
  MRNUMBER = {3051373},
MRREVIEWER = {Pawel\ Sosna},
       DOI = {10.1007/978-1-4614-5292-8\_5},
}

@misc{Zaimi,
  author = {Zaimi, Gjergji},
  title  = {Answer to ``{L}ang's {J}acobian identity:
            slicker, elementary proof?''},
  year   = {2018},
  month  = aug,
  howpublished = {MathOverflow},
  note   = {\url{https://mathoverflow.net/a/309203}}
}

@book {Stanley:EC1,
    AUTHOR = {Stanley, Richard P.},
     TITLE = {Enumerative combinatorics. {V}olume 1},
    SERIES = {Cambridge Studies in Advanced Mathematics},
    VOLUME = {49},
   EDITION = {Second},
 PUBLISHER = {Cambridge University Press, Cambridge},
      YEAR = {2012},
     PAGES = {xiv+626},
      ISBN = {978-1-107-60262-5},
   MRCLASS = {05-02 (05A15 06-02)},
  MRNUMBER = {2868112},
}

@book {BR:CMT,
    AUTHOR = {Brualdi, Richard A. and Ryser, Herbert J.},
     TITLE = {Combinatorial matrix theory},
    SERIES = {Encyclopedia of Mathematics and its Applications},
    VOLUME = {39},
 PUBLISHER = {Cambridge University Press, Cambridge},
      YEAR = {1991},
     PAGES = {x+367},
      ISBN = {0-521-32265-0},
   MRCLASS = {05C50 (05B15 05B20)},
  MRNUMBER = {1130611},
MRREVIEWER = {S.\ K.\ Tharthare},
       DOI = {10.1017/CBO9781107325708},
}

@misc{AOPP:Completeintersection,
      title={{P}arseval--{R}ayleigh identities for homogeneous complete intersections}, 
      author={Karim Alexander Adiprasito and Ryoshun Oba and Stavros Argyrios Papadakis and Vasiliki Petrotou},
      year={2025},
      eprint={2511.05288},
      archivePrefix={arXiv},
      primaryClass={math.AC},
}

@article {KLS,
    AUTHOR = {Karu, Kalle and Larson, Matt and Stapledon, Alan},
     TITLE = {Differential operators, anisotropy, and simplicial spheres},
   JOURNAL = {Int. Math. Res. Not. IMRN},
  FJOURNAL = {International Mathematics Research Notices. IMRN},
      YEAR = {2026},
    NUMBER = {13},
     PAGES = {Paper No. rnag147, 15},
      ISSN = {1073-7928,1687-0247},
   MRCLASS = {13F55 (55M25)},
  MRNUMBER = {5095281},
       DOI = {10.1093/imrn/rnag147},
}

\end{document}